%% file: smonhigh.tex
\documentclass[12pt,reqno]{amsart}

\input{macros.tex}

\usepackage{enumitem}
\usepackage{mathtools}
\usepackage{bbm}

\newtheorem{example}[theorem]{Example}

\title[Rate-optimal higher-order AFEM for strongly monotone PDEs]
{Rate-optimal higher-order adaptive FEM\\ for strongly monotone nonlinear PDEs}

\author{Dario~Ferloni}
\author{Gregor~Gantner}
\address{University of Twente, Faculty of Electrical Engineering, Mathematics and Computer Science,
Hallenweg 19, 7522 NH Enschede, Netherlands}
\email{dario.ferloni@utwente.nl}
\email{gregor.gantner@utwente.nl}
\urladdr{\href{https://orcid.org/0000-0002-0324-5674}{orcid.org/0000-0002-0324-5674} (G. Gantner)}
\thanks{AI contributed substantially to the research presented in this paper. In particular, the mathematical ideas emerged from an extended discussion with AI. The authors verified, corrected, generalized, and rewrote the arguments and take full responsibility for the content of this paper.
DF and GG were funded by the German Research Foundation (DFG) under grant 545527047.}


\begin{document}

\begin{abstract}
We prove optimal convergence of a standard adaptive finite element method of arbitrary polynomial degree $p\ge1$ for a class of strongly monotone nonlinear elliptic PDEs.
The adaptive algorithm is based on the usual weighted-residual error estimator and D\"orfler marking.
In particular, we extend the optimality result of Garau, Morin, and Zuppa [Numer.~Math.~Theory Methods Appl.~5 (2012), 131--156] from lowest-order FEM ($p=1$) to higher-order FEM ($p>1$). 
The main difficulty is to control the difference of the volume residuals of two discrete functions, for which standard stability estimates
are generally unavailable.
To overcome this difficulty, we verify the axioms of adaptivity with respect to a modified distance between discrete functions.
Building on the recent quasi-orthogonality result of Feischl and Niederkofler [arXiv:2611.25919, 2026], our analysis avoids energy arguments and thus does not require the nonlinear operator to admit a potential.
\end{abstract}

\date{}
\maketitle

\section{Introduction}
\label{sec:intro}
\input{intro.tex}

\section{Model problem and assumptions}
\label{sec:model}
\input{model.tex}

\section{Adaptive algorithm and main result}
\label{sec:afem}
\input{adaptivity.tex}

\section{Modified stability of volume residual}
\label{sec:local}
\input{residual.tex}

\section{Proof of Theorem~\ref{thm:main}}
\label{sec:proof}
\input{proofs.tex}

\appendix
\section{Proof of Lemma~\ref{lem:sublevel}}
\label{sec:hessian}
\input{lemma.tex}

\bibliographystyle{alpha}
\bibliography{literature_main.bib}

\end{document}

%% file: macros.tex
\usepackage{amsmath,amssymb,ifthen}
\usepackage{fullpage}
\usepackage{graphicx,psfrag,subfigure}
\usepackage{color}
\usepackage{moreverb}
\usepackage{amsthm}
\usepackage{mathrsfs}
\usepackage{hhline}
\IfFileExists{bbm.sty}{\usepackage{bbm}}{}
\usepackage[english]{babel}
\usepackage{tikz}
\usetikzlibrary{calc,math}
\usepackage{pgfplots}
\usepackage[utf8]{inputenc}
\usepackage[T1]{fontenc}
\usepackage{amsfonts}
\usepackage{enumerate}
\usepackage{hyperref}

\let\div\relax
\DeclareMathOperator{\div}{\mathrm{div}}

\renewcommand{\d}{\,{\rm d}} 
\DeclareMathOperator{\diam}{diam}

\newcommand{\const}[1]{C_{\text{\rm#1}}}
\newcommand{\contr}[1]{q_{\rm #1}}

\newcommand{\norm}[3][]{#1\|#2#1\|_{#3}}

\newcommand{\dual}[3][]{#1\langle#2\,,\,#3#1\rangle}

\newcommand\refine{{\tt refine}}

\newcommand\A{\mathbb{A}}

\newcommand\N{\mathbb{N}}
\newcommand\R{\mathbb{R}}
\newcommand\T{\mathbb{T}}

\newcommand\MM{\mathcal M}

\newcommand\PP{{\mathcal P}}

\newcommand\TT{\mathcal T}
\newcommand\UU{\mathcal U}

\newcommand{\XX}{\mathcal{X}}

\makeatletter
\newcommand{\eqreff}{\@ifstar\@eqreffstar\@eqreff}
\def\@eqreffstar#1#2{\stackrel{\mathclap{\eqref{#1}}}{#2}}
\def\@eqreff#1#2{\stackrel{\eqref{#1}}{#2}}
\makeatother

\numberwithin{equation}{section}
\numberwithin{figure}{section}
\newtheorem{theorem}{Theorem}[section]

\newtheorem{lemma}[theorem]{Lemma}

\newtheorem{algorithm}[theorem]{Algorithm}

\newtheorem{remark}[theorem]{Remark}

\newcommand*\patchAmsMathEnvironmentForLineno[1]{%
  \expandafter\let\csname old#1\expandafter\endcsname\csname #1\endcsname
  \expandafter\let\csname oldend#1\expandafter\endcsname\csname end#1\endcsname
  \renewenvironment{#1}%
     {\linenomath\csname old#1\endcsname}%
     {\csname oldend#1\endcsname\endlinenomath}}%
\newcommand*\patchBothAmsMathEnvironmentsForLineno[1]{%
  \patchAmsMathEnvironmentForLineno{#1}%
  \patchAmsMathEnvironmentForLineno{#1*}}%
\AtBeginDocument{%
\patchBothAmsMathEnvironmentsForLineno{equation}%
\patchBothAmsMathEnvironmentsForLineno{align}%
\patchBothAmsMathEnvironmentsForLineno{flalign}%
\patchBothAmsMathEnvironmentsForLineno{alignat}%
\patchBothAmsMathEnvironmentsForLineno{gather}%
\patchBothAmsMathEnvironmentsForLineno{multline}%
}
\usepackage[mathlines]{lineno}

%% file: intro.tex

Adaptive finite element methods (AFEM) are well established for the numerical approximation of elliptic partial differential equations (PDEs).
For linear elliptic PDEs, convergence with optimal algebraic rates is by now well understood;
see, e.g., the seminal works~\cite{stevenson07,ckns08} and the overviews \cite{cfpp14,bcnv24} and the references therein.

For nonlinear elliptic PDEs, however, the available theory is less complete.

For the $\alpha$-Laplacian, Diening and Kreuzer~\cite{dk08} proved linear convergence of an AFEM,
while optimal algebraic convergence rates were subsequently established by Belenki, Diening, and Kreuzer~\cite{bdk12}.
Both works restrict their analysis to lowest-order FEM ($p=1$).

For a class of strongly monotone and Lipschitz continuous nonlinear operators, Garau, Morin, and Zuppa~\cite{gmz12} proved optimal convergence of a standard AFEM.
Subsequent works extended this analysis to adaptive algorithms incorporating iterative linearization and inexact algebraic solvers;
see, e.g.,~\cite{ghps18,hw20b,ghps21,hpw21,hpsv21,mps27,bglp27}.

As already pointed out in~\cite[Remark~6.2]{gmz12}, 
the main difficulty in extending the analysis of \cite{gmz12} to higher-order FEM lies in the stability of the volume residual with respect to the $H^1$-norm.
Indeed, the chain rule gives rise to a term involving the Hessian of the discrete functions.
While this term vanishes for piecewise affine functions,
standard inverse estimates are insufficient to control it for higher-order polynomials; see Example~\ref{ex:sharp} below. 

In the present work, we overcome this difficulty by introducing a modified distance between discrete functions that additionally accounts for the difference of the volume residuals.
The key ingredient of our analysis is a novel local stability estimate (Theorem~\ref{thm:comparison}) for the volume residuals of arbitrary discrete functions.
Its proof exploits a decay assumption on the second derivatives of the nonlinear flux at infinity,
which is satisfied by numerous nonlinearities from the literature.
A second key ingredient is the recent general quasi-orthogonality result of Feischl and Niederkofler~\cite{fn26},
which allows us to dispense with the assumption that the nonlinear operator admits a potential. 
Combining these two ingredients, we verify a variant of the axioms of adaptivity~\cite{cfpp14}.
For the standard adaptive algorithm based on the weighted-residual error estimator and D\"orfler marking, 
we thus prove linear convergence at optimal algebraic rate with respect to the number of mesh elements for arbitrary polynomial degrees $p\ge1$.

\subsection{Outline}\label{sec:outline}
Section~\ref{sec:notation} fixes some general notation. 
Section~\ref{sec:model} introduces the model problem and discusses the assumptions on the nonlinear flux.
In Section~\ref{sec:afem}, we formulate the adaptive algorithm and state our main result.
The proof in Section~\ref{sec:proof} is based on the verification of the axioms of adaptivity with respect to a modified distance.
A key ingredient is a novel stability estimate for the volume residuals, which we establish in Section~\ref{sec:local}.
Its proof relies on an auxiliary estimate for the Hessian of polynomials on gradient sublevel sets, which we prove in Appendix~\ref{sec:hessian}.

\subsection{General notation} \label{sec:notation}
Throughout and without any ambiguity, $|\cdot|$ denotes the absolute value of scalars, the Euclidean norm of vectors, the Frobenius norm of matrices and tensors, or the measure of a set. 
For matrices $X,Y\in\R^{d\times d}$, we denote the Frobenius inner product by $X:Y\coloneqq \sum_{i,j=1}^d X_{ij}Y_{ij}$.
In particular, $|X|^2 = X:X$.
For measurable sets $\omega\subset\R^d$, we abbreviate $\norm{\cdot}{\omega} \coloneqq \norm{\cdot}{L^2(\omega)}$.
We write $A\lesssim B$ to abbreviate $A\le CB$ with some generic constant $C>0$ which is clear from the context.
Moreover, $A\eqsim B$ abbreviates $A\lesssim B\lesssim A$.

%% file: model.tex

In this section, we state the model problem and discuss the precise assumptions on the nonlinearity. 

\subsection{Model problem}
Let $\Omega\subset\R^d$, $d\in\{2,3\}$, be a bounded polyhedral Lipschitz domain.
Given a right-hand side $f\in L^2(\Omega)$ and a strongly monotone Lipschitz continuous nonlinear flux $A\colon\Omega\times\R^d\to\R^d$, 
we consider
\begin{equation}\label{eq:pde}
	-\div A(\cdot,\nabla u)
	= f\quad\text{in }\Omega,
	\qquad u
	= 0\quad\text{on }\partial\Omega .
\end{equation}
We abbreviate $\XX \coloneqq H^1_0(\Omega)$ and seek the solution $u\in\XX$ of the weak formulation
\begin{equation}\label{eq:weak}
	\dual{\mathcal{A} u}{v}
	\coloneqq \int_\Omega A(\cdot,\nabla u)\cdot\nabla v\d x
	= \int_\Omega fv\d x 
	\eqqcolon \dual{F}{v}
	\qquad\text{for all }v\in\XX .
\end{equation}
To eventually prove optimal convergence rates of the considered adaptive algorithm, we require the additional regularity $f\in L^d(\Omega)$ of the right-hand side.

\subsection{Assumptions on the nonlinearity}
\label{sec:flux}
Let $\TT_0$ be a fixed conforming triangulation of $\Omega$ into compact simplices. 
For each $T\in\TT_0$, assume that $A|_{{\rm int}(T)\times\R^d}$ admits an extension in $C^1(T\times\R^d;\R^d)$.
Note that we do not assume continuity at the interior faces. 
For almost every $x\in\Omega$ and all $\xi,\zeta\in\R^d$, we assume the following bounds with constants independent of $x,\xi,\zeta$.
\begin{enumerate}[label=\textup{(N\arabic*)},ref=N\arabic*,leftmargin=3.6em]
\item\label{n:ell} \emph{Uniform ellipticity and boundedness of Jacobian.}
For some $0<\alpha\le L$,
\[
	\alpha|\zeta|^2
	\le D_\xi A(x,\xi)\zeta\cdot\zeta,
	\qquad |D_\xi A(x,\xi)\zeta|
	\le L|\zeta|.
\]
\item\label{n:space} \emph{Lipschitz continuity of spatial divergence.}
For some $\const{div}\ge0$,
\[
	|\div_x A(x,\xi)-\div_x A(x,\zeta)|
	\le \const{div}|\xi-\zeta|.
\]
\item\label{n:decay} \emph{Decay of second derivatives of flux.}
We have $A(x,\cdot)\in C^2(\R^d;\R^d)$ and, for some $\const{dec},\sigma>0$,
\[
	|D_\xi^2 A(x,\xi)|
	\le \const{dec}(1+|\xi|)^{-1-\sigma}.
\]
\end{enumerate}
We already mention that \eqref{n:decay} can be omitted for lowest-order FEM; see Sections~\ref{sec:gmz} and~\ref{sec:convergence}.

For almost every $x\in\Omega$ and all $\xi,\zeta\in\R^d$, the fundamental theorem of calculus gives
\begin{equation}
	A(x,\xi)-A(x,\zeta)
	= \int_0^1 D_\xi A\big(x,\zeta+t(\xi-\zeta)\big)(\xi-\zeta)\d t.
\end{equation}
Taking $\xi=\nabla v(x)$ and $\zeta=\nabla w(x)$ and applying~\eqref{n:ell} under the integral yields, for all $v,w\in\XX$,
\begin{equation}\label{eq:mon}
	\alpha\norm{\nabla(v-w)}{\Omega}^2
	\le \dual{\mathcal{A} v-\mathcal{A} w}{v-w},
	\qquad \norm{\mathcal{A} v-\mathcal{A} w}{\XX'}
	\le L\norm{\nabla(v-w)}{\Omega}.
\end{equation}
Hence, $\mathcal{A}$ is strongly monotone and Lipschitz continuous 
so that the main theorem on monotone operators \cite[Theorem~25.B]{zeidler90} guarantees the unique solvability of \eqref{eq:weak} on each closed subspace of $\XX$. 
Importantly, we do not assume that $\mathcal{A}$ has a potential.

\subsection{Stability of volume residual}
\label{sec:gmz}
Existing optimality results of adaptive FEM for strongly monotone quasilinear PDEs, e.g., \cite{ghps18,ghps21,hpw21,hpsv21,mps27,bglp27}, are restricted to the lowest-order case $p=1$. 
The reason for this is the lack of the axioms of adaptivity \emph{stability on nonrefined elements} and \emph{reduction on refined elements} from \cite{cfpp14}, which originate from the seminal works~\cite{dk08,ckns08}. 
To prove it, the difference of the volume residuals corresponding to two discrete ansatz functions $v,w$ must be controlled. 
Given $p\in\N$ and a compact simplex $T$ contained in an element of $\TT_0$, let $\PP^p(T)$ be the space of polynomials of total degree at most $p$.
With $h_T:=|T|^{1/d}$, one requires the following stability of the volume residual for any $v,w \in \PP^p(T)$, 
\begin{equation}\label{eq:stability_idea}
\begin{aligned}
	h_T \norm{[f + \div A(\cdot,\nabla v)] - [f + \div A(\cdot,\nabla w)]}{T}
	&= h_T \norm{\div[A(\cdot,\nabla v)- A(\cdot,\nabla w)]}{T}
	\\
	&\lesssim \norm{\nabla(v - w)}{T}. 
\end{aligned}
\end{equation}
The chain rule gives
\begin{subequations}\label{eq:chain}
\begin{align}
		\div[A(\cdot,\nabla v)- A(\cdot,\nabla w)]
		&= D_\xi A(\cdot,\nabla w):D^2(v-w) \label{eq:d2_diff}
		\\
		&\quad+(\div_x A)(\cdot,\nabla v)-(\div_x A)(\cdot,\nabla w) \label{eq:div_diff}
		\\
		&\quad+[D_\xi A(\cdot,\nabla v)-D_\xi A(\cdot,\nabla w)]:D^2v. \label{eq:d_diff} 
\end{align}
\end{subequations}
In case of a linear flux $A(x,\xi)=B(x)\xi$, the third term~\eqref{eq:d_diff} vanishes
and~\eqref{eq:stability_idea} readily follows from~\eqref{n:ell}, \eqref{n:space}, and an inverse estimate.
In the nonlinear case, for $p=1$, only the second term~\eqref{eq:div_diff} is present
and~\eqref{eq:stability_idea} readily follows from Lipschitz continuity of the spatial divergence~\eqref{n:space}.
Similarly, also for $p\ge2$, \eqref{eq:d2_diff} can be controlled by boundedness of the Jacobian~\eqref{n:ell} and an inverse estimate,
while~\eqref{eq:div_diff} can be controlled by~\eqref{n:space}.
Hence, only the third term~\eqref{eq:d_diff} poses a challenge.

The fundamental theorem of calculus applied componentwise to $D_\xi A$ yields
\begin{equation}\label{eq:segment}
	D_\xi A(\cdot,\nabla v)-D_\xi A(\cdot,\nabla w)
	= \int_0^1 D_\xi^2 A\big(\cdot,\nabla v+t\nabla(w-v)\big)[\nabla(v-w)]\d t,
\end{equation}
where $D_\xi^2 A(x,\xi)[\zeta]$ denotes the derivative of $D_\xi A(x,\cdot)$
at $\xi$ in direction $\zeta$.
If $|\nabla v|\ge2|\nabla(v-w)|$, the reverse triangle inequality gives
$|\nabla v+t\nabla(w-v)|\ge|\nabla v|/2$ for all $t\in[0,1]$.
In this case, we exploit the decay condition~\eqref{n:decay}, 
whereas in the complementary case we only use the uniform boundedness of $D_\xi A$ and $D_\xi^2 A$ from~\eqref{n:ell} and \eqref{n:decay}, respectively. 
Together with~\eqref{eq:segment}, this yields
\[
	|D_\xi A(\cdot,\nabla v)-D_\xi A(\cdot,\nabla w)|
	\lesssim
	\begin{cases}
		\displaystyle\frac{|\nabla(v-w)|}{(1+|\nabla v|)^{1+\sigma}}
			&\text{if }|\nabla v|\ge2|\nabla(v-w)|,
		\\[1ex]
		\min\{1,|\nabla(v-w)|\}
			&\text{otherwise}.
	\end{cases}
\]
In both cases, the remaining challenge is to control the Hessian $D^2v$ in the last term of~\eqref{eq:chain}. 
This is addressed Theorem~\ref{thm:comparison} below by means of an auxiliary estimate for the Hessian on gradient sublevel sets proved in Appendix~\ref{sec:hessian}.
As the following example shows, the classical stability \eqref{eq:stability_idea} cannot hold in general for $p\ge2$, which motivates the additional term on the right-hand side of the modified stability~\eqref{eq:quant} and the introduction of the modified distance~\eqref{eq:dist} in the axioms of adaptivity verified in Section~\ref{sec:proof} below.

\begin{example}[Failure of classical local stability for higher-order FEM]\label{ex:sharp}
Consider the nonlinearity $A(\xi):=(1+e^{-|\xi|^2})\xi$,
which satisfies~\eqref{n:ell}--\eqref{n:decay}
(see also Section~\ref{sec:examples} below),
and fix a compact simplex $T$ containing the origin in its interior.
For any $M>0$ and $p\ge2$, define $v_M,w_M\in\PP^p(T)$ by
\[
	v_M(x):=\frac M2 x_1^2,
	\qquad
	w_M(x):=v_M(x)+x_1.
\]
With $e_1$ denoting the first coordinate vector, we have
$\nabla v_M=Mx_1e_1$ and $\nabla w_M=(Mx_1+1)e_1$.
In particular,
\begin{equation}\label{eq:constant gradient}
	\norm{\nabla(v_M-w_M)}{T}
	= \norm{e_1}{T}
	= |T|^{1/2},
\end{equation}
independently of $M$.
On the other hand, with $\widetilde a(t):=(1+e^{-t^2})t$,
we have $A(te_1)=\widetilde a(t)e_1$.
Hence, the chain rule gives
\[
	\div[A(\nabla v_M)-A(\nabla w_M)]
	= \partial_{x_1}\big(\widetilde a(Mx_1)-\widetilde a(Mx_1+1)\big)
	= M\big(\widetilde a'(Mx_1)-\widetilde a'(Mx_1+1)\big),
\]
where $\widetilde a'(t)=1+(1-2t^2)e^{-t^2}$.
Since $\widetilde a'$ is continuous and
$\widetilde a'(0)-\widetilde a'(1)=1+e^{-1}>0$,
there exists $c>0$ such that
\[
	|\widetilde a'(t)-\widetilde a'(t+1)|
	\ge \frac{1+e^{-1}}{2}
	\qquad\text{for all }|t|\le c.
\]
Choosing $t:=Mx_1$, we thus obtain
\[
	|\div[A(\nabla v_M)-A(\nabla w_M)]|
	\ge M\frac{1+e^{-1}}{2}
	\gtrsim M
	\qquad\text{for }|x_1|\le c/M.
\]
As $T$ is fixed and contains the origin in its interior,
the strip $T\cap\{|x_1|\le c/M\}$ has measure comparable to $M^{-1}$
for sufficiently large $M$.
It follows that
\[
	h_T\norm{\div[A(\nabla v_M)-A(\nabla w_M)]}{T}
	\gtrsim h_T M|T\cap\{|x_1|\le c/M\}|^{1/2}
	\simeq h_T\sqrt M
	\xrightarrow{M\to\infty}\infty.
\]
In view of~\eqref{eq:constant gradient},
this contradicts~\eqref{eq:stability_idea}.
\end{example}

\subsection{Examples of admissible nonlinearities}
\label{sec:examples}
Garau, Morin, and Zuppa~\cite{gmz12} and several subsequent works building on their convergence analysis, e.g., \cite{ghps18,hw20b,ghps21,hpw21,hpsv21,mps27,bglp27}, consider radial nonlinearities of the form
\[
	A(x,\xi)
	:= a(x,|\xi|^2)\xi,
\]
More precisely,~\cite[Section~2.1]{gmz12} assumes that
$a\colon \Omega\times[0,\infty)\to[0,\infty)$ satisfies
$a(x,\cdot)\in C^1([0,\infty))$ for all $x\in\Omega$
and that there exist constants $0<c_a\le C_a$ such that
\begin{equation}\label{eq:gmz1}
	c_a
	\le a(x,t)+2t\partial_t a(x,t)
	\le C_a
\end{equation}
for all $x\in\Omega$ and $t>0$.
Moreover, there exists a constant $\const{lip}>0$ such that
\begin{equation}\label{eq:gmz2}
	|a(x,t)-a(y,t)|+t|\partial_t a(x,t)-\partial_t a(y,t)|
	\le \const{lip}|x-y|
\end{equation}
for all $T\in\TT_0$, $x,y\in{\rm int}(T)$, and $t>0$.
Since~\eqref{eq:gmz1} gives
\[
	c_a
	\le \frac{\d}{\d s}\big(sa(x,s^2)\big)
	= a(x,s^2)+2s^2\partial_t a(x,s^2)
	\le C_a,
\]
integration over $(0,\sqrt t)$ and division by $\sqrt t>0$ also imply
\begin{equation}\label{eq:gmz3}
	c_a\le a(x,t)\le C_a.
\end{equation}
By continuity,~\eqref{eq:gmz1}--\eqref{eq:gmz3} also hold for $t=0$.

To relate these assumptions to~\eqref{n:ell} and~\eqref{n:space},
we note that the Jacobian
\begin{equation}\label{eq:radialJ}
	D_\xi A(x,\xi)
	= a(x,t)I+2\partial_t a(x,t)\,\xi\otimes\xi
\end{equation}
is symmetric with eigenvalues $a(x,t)$ and $a(x,t)+2t\partial_t a(x,t)$.
Hence, in view of~\eqref{eq:gmz3}, assumption~\eqref{eq:gmz1} is equivalent to~\eqref{n:ell} with $\alpha=c_a$ and $L=C_a$.

Moreover, for all $T\in\TT_0$, $x,y\in {\rm int}(T)$, and $\xi\in\R^d$
with $t:=|\xi|^2$, assumption~\eqref{eq:gmz2} yields
\[
	|D_\xi A(x,\xi)-D_\xi A(y,\xi)|
	\le \sqrt d\,|a(x,t)-a(y,t)|
		+2t|\partial_t a(x,t)-\partial_t a(y,t)|
	\lesssim |x-y|,
\]
where we used $|I|=\sqrt d$ and $|\xi\otimes\xi|=|\xi|^2$.
Arguing as in~\cite[Lemma~3.3 and Step~1 of the proof of Lemma~3.2]{gmz12},
the fundamental theorem of calculus thus gives for all $\xi,\zeta\in\R^d$,
\begin{align*}
	&|[A(x,\xi)-A(x,\zeta)]-[A(y,\xi)-A(y,\zeta)]|
	\\
	&\quad\le |\xi-\zeta|\int_0^1
		|D_\xi A(x,\zeta+s(\xi-\zeta))
		-D_\xi A(y,\zeta+s(\xi-\zeta))|\d s
	\\
	&\quad\lesssim |x-y|\,|\xi-\zeta|.
\end{align*}
For $x\in{\rm int}(T)$ and $i\in\{1,\ldots,d\}$,
choosing $y:=x+he_i$ with sufficiently small $h>0$ yields
\[
	\left|
	\frac{A_i(x+he_i,\xi)-A_i(x,\xi)}{h}
	-\frac{A_i(x+he_i,\zeta)-A_i(x,\zeta)}{h}
	\right|
	\lesssim |\xi-\zeta|.
\]
Passing to the limit $h\to0$ and summing over $i$, we obtain
\begin{align*}
	|(\div_x A)(x,\xi)-(\div_x A)(x,\zeta)|
	\le \sum_{i=1}^d
		|\partial_{x_i}A_i(x,\xi)-\partial_{x_i}A_i(x,\zeta)|
	\lesssim |\xi-\zeta|,
\end{align*}
which proves~\eqref{n:space}.

Assumption~\eqref{n:decay} additionally requires twice continuous differentiability of $A(x,\cdot)$ and decay of its second derivatives at infinity.
Neither requirement follows from~\eqref{eq:gmz1}--\eqref{eq:gmz2}.
For radial nonlinearities, a sufficient condition for~\eqref{n:decay}
is that $a(x,\cdot)\in C^2([0,\infty))$ and, for some $\sigma>0$,
\begin{equation}\label{eq:radial_decay}
	|\partial_t a(x,t)|+t|\partial_t^2 a(x,t)|
	\lesssim (1+t)^{-1-\sigma/2}
\end{equation}
uniformly in $x\in\Omega$ and $t\ge0$.
Indeed, differentiating the Jacobian~\eqref{eq:radialJ} in direction $\zeta\in\R^d$ yields
\[
	D_\xi^2 A(x,\xi)[\zeta]
	= 2\partial_t a(x,t)(\xi\cdot\zeta)I
		+2\partial_t a(x,t)(\zeta\otimes\xi+\xi\otimes\zeta)
		+4\partial_t^2 a(x,t)(\xi\cdot\zeta)\,\xi\otimes\xi.
\]
Since $t=|\xi|^2$ and $|\xi\otimes\zeta|=|\xi||\zeta|$, the Cauchy--Schwarz inequality and~\eqref{eq:radial_decay} give
\[
	|D_\xi^2 A(x,\xi)|
	\lesssim |\xi|\,|\partial_t a(x,t)|
		+|\xi|^3\,|\partial_t^2 a(x,t)|
	= |\xi|\big(|\partial_t a(x,t)|+t|\partial_t^2 a(x,t)|\big)
	\lesssim (1+|\xi|)^{-1-\sigma}.
\]

In particular, straightforward computations show that the nonlinearities from electromagnetism, prescribed mean curvature, and fictitious gas flow considered in~\cite[Examples~2.1, 2.2, and~2.4]{gmz12} satisfy~\eqref{eq:radial_decay}.
The same holds for all nonlinearities employed in the numerical experiments of~\cite{ghps18,hw20b,ghps21,hpw21,hpsv21,mps27,bglp27}. 
The numerical experiments of~\cite{mps27,bglp27} exhibit optimal convergence also for higher-order FEM with polynomial degrees up to $p=4$, which is beyond the scope of the analysis therein.

%% file: adaptivity.tex

In this section, we formulate a standard adaptive algorithm steered by the weighted-residual estimator and state our main result on linear convergence of this algorithm at optimal algebraic rate with respect to the number of mesh elements.

\subsection{Meshes}
\label{sec:meshes}
Recall the conforming triangulation $\TT_0$ from Section~\ref{sec:flux}.
For local mesh refinement, we use newest-vertex bisection (NVB).
We refer to~\cite{stevenson08} for NVB with admissible $\TT_0$ and $d \ge 2$, to~\cite{kpp13} for NVB with general $\TT_0$ for $d=2$, and to the recent work~\cite{dgs26} for NVB with general $\TT_0$ in any space dimension $d \ge 2$.

For each mesh $\TT_H$ and $\MM_H \subseteq \TT_H$, let
$
  \TT_h \coloneqq \refine(\TT_H, \MM_H)
$
be the coarsest conforming refinement of $\TT_H$ such that
(at least) all elements $T \in \MM_H$
have been refined by NVB, i.e.,
$\MM_H  \subseteq \TT_H \backslash \TT_h$.
To abbreviate notation, we write
$
  \TT_h \in \T(\TT_H)
$
if $\TT_h$ can be obtained from $\TT_H$ by finitely many
steps of NVB. In particular,
$\T \coloneqq \T(\TT_0)$ denotes the set of all meshes that can be obtained from $\TT_0$.

We recall the following four properties of NVB that will be exploited below.
\begin{enumerate}[label=\textup{(R\arabic*)},ref=R\arabic*,leftmargin=3.6em]
\item\label{refinement:shape regularity} \emph{Uniform shape regularity.}
For some $\const{shape}\ge1$, all $\TT_H\in\T$, and all $T\in\TT_H$, we have
\[
	\diam(T)
	\le \const{shape}|T|^{1/d}.
\]
\item\label{refinement:child estimate} \emph{Child estimate.}
For some $\const{child}\ge2$, all $\TT_H\in\T$, and all $\MM_H\subseteq\TT_H$,
the refinement $\TT_h:=\refine(\TT_H,\MM_H)$ satisfies
\[
	\#\TT_H+\#(\TT_H\setminus\TT_h)
	\le \#\TT_h
	\le \const{child}\,\#(\TT_H\setminus\TT_h)+\#(\TT_H\cap\TT_h).
\]
\item\label{refinement:overlay estimate} \emph{Overlay estimate.}
For all $\TT_H,\TT_h\in\T$, there exists a common refinement
$\TT_H\oplus\TT_h\in\T(\TT_H)\cap\T(\TT_h)$ such that
\[
	\#(\TT_H\oplus\TT_h)
	\le \#\TT_H+\#\TT_h-\#\TT_0.
\]
\item\label{refinement:closure estimate} \emph{Mesh-closure estimate.}
For some $\const{cls}\ge1$, each sequence $(\TT_\ell)_{\ell\in\N_0}$
of successively refined meshes, i.e.,
$\TT_{\ell+1}:=\refine(\TT_\ell,\MM_\ell)$ with $\MM_\ell\subseteq\TT_\ell$
for all $\ell\in\N_0$, satisfies
\[
	\#\TT_\ell-\#\TT_0
	\le \const{cls}\sum_{\ell'=0}^{\ell-1}\#\MM_{\ell'}
	\quad\text{for all }\ell\in\N_0.
\]
\end{enumerate}
For the corresponding proofs, we refer to~\cite{stevenson07,dgs26} for~\eqref{refinement:shape regularity}, to~\cite{gss14b} for~\eqref{refinement:child estimate}, to~\cite{stevenson07, ckns08} for~\eqref{refinement:overlay estimate}, and to~\cite{bdd04, stevenson08, kpp13, dgs26} for~\eqref{refinement:closure estimate}.

\subsection{Discretization}

For fixed $p\in\N$ and for any mesh $\TT_H \in \T$, associate the conforming finite element space
\[
	\XX_H
	\coloneqq \{v\in\XX:v|_T\in\PP^p(T)\text{ for all }T\in\TT_H\},
\]
where $\PP^p(T)$ denotes the space of polynomials of total degree at most $p$ on $T$.
The discrete formulation of~\eqref{eq:weak} reads:
Find $u_H\in\XX_H$ such that
\begin{equation}\label{eq:galerkin}
	\dual{\mathcal{A} u_H}{v_H}
	= \dual{F}{v_H}\quad\text{for all }v_H\in\XX_H .
\end{equation}
As already mentioned in Section~\ref{sec:flux}, \eqref{eq:galerkin} inherits well-posedness from the continuous level.

\subsection{Weighted-residual estimator}
For $v_H\in\XX_H$, $T\in\TT_H\in\T$, and $\UU_{H}\subseteq\TT_H$, define the weighted-residual error indicators
\begin{equation}\label{eq:estimator}
	\begin{aligned}
		\eta_H(T;v_H)^2
		&\coloneqq h_T^2\norm{f+\div A(\cdot,\nabla v_H)}{T}^2 +h_T\norm{\lbrack \! \lbrack ( A(\cdot,\nabla v_H)\cdot n) \rbrack \! \rbrack}{\partial T\cap \Omega}^2,
		\\
		\eta_H(\UU_{H};v_H)^2
		&\coloneqq \sum_{T\in\UU_{H}}\eta_H(T;v_H)^2,
	\end{aligned}
\end{equation}
where $n$ denotes the outward unit normal vector on $\partial T \cap \Omega$ and $\lbrack \! \lbrack \cdot \rbrack \! \rbrack$ denotes the jump across the skeleton of $\TT_H$.
We abbreviate the full estimator $\eta_H(v_H)\coloneqq \eta_H(\TT_H;v_H)$.
Moreover, we write $\eta_H(\UU_{H}) \coloneqq \eta_H(\UU_{H};u_H)$ and $\eta_H \coloneqq \eta_H(u_H)$ for the Galerkin approximation $u_H$ from~\eqref{eq:galerkin}.

\subsection{Adaptive algorithm}
We use the estimator to steer the following standard adaptive algorithm. 

\begin{algorithm}[Adaptive FEM]\label{alg:afem}
\normalfont
Given an initial mesh $\TT_0$ and adaptivity parameters $0<\theta\le1$ and $\const{mark}\in [1,\infty]$, 
iterate the following steps for each $\ell\in\N_0$:
\begin{enumerate}[label=\textup{(\roman*)},leftmargin=2.8em]
\item \textsc{Solve.} Compute the Galerkin approximation $u_\ell\in\XX_\ell$ from~\eqref{eq:galerkin}.
\item \textsc{Estimate.} Compute the indicators $\eta_\ell(T)$ from~\eqref{eq:estimator} for all $T \in \TT_\ell$.
\item \textsc{Mark.} Choose an up to $\const{mark}$ minimal $\MM_\ell\subseteq\TT_\ell$ satisfying the D\"orfler marking
\begin{equation}\label{eq:mark}
	\theta\eta_\ell^2
	\le \eta_\ell(\MM_\ell)^2.
\end{equation}
\item \textsc{Refine.} Generate $\TT_{\ell+1}\coloneqq \refine(\TT_\ell, \MM_\ell)$ by NVB.
\end{enumerate}
\end{algorithm}

\subsection{Linear convergence at optimal rate}
\label{sec:convergence}
We now present our main convergence result of Algorithm~\ref{alg:afem}. 
In the lowest-order case $p=1$, the result is already well known and goes back to \cite{gmz12}. 
The novelty is the extension to arbitrary $p\in\N$. 
For $s>0$ define the standard approximation class by
\begin{equation}\label{eq:class}
	u \in \A_s \quad :\Longleftrightarrow \quad 
	\norm{u}{\A_s}
	\coloneqq \sup_{N\in\N_0}(N+1)^s \inf_{\substack{\TT_H\in\T
	\\
	\#\TT_H-\#\TT_0
	\le N}}\eta_H < \infty.
\end{equation}
Note that $u\in\A_s$ if and only if convergence of the estimator at rate $s$ is possible for optimally chosen (unknown) meshes.

\begin{theorem}[Linear convergence at optimal rate]\label{thm:main}
Suppose the assumptions of Section~\ref{sec:flux} for the nonlinear flux $A$ and $f\in L^d(\Omega)$.
Let $p\in\N$ be arbitrary, where for $p=1$, the decay assumption~\eqref{n:decay} and $f\in L^d(\Omega)$ can be omitted. 
Then for all adaptivity parameters $0<\theta\le1$ and $\const{mark}\in[1,\infty]$,
there exist $\const{lin}\ge1$ and $0<\contr{lin}<1$ such that 
\begin{equation}\label{eq:linear}
	\eta_{\ell+n}
	\le \const{lin}\contr{lin}^n\eta_\ell
	\quad\text{for all } \ell,n\in\N_0.
\end{equation}
There further exists $\theta_\star>0$ such that, if $0<\theta<\theta_\star$ and $\const{mark}<\infty$, then for each $s>0$ there exist $c_{\mathrm{opt}},\const{opt}>0$ such that
\begin{equation}\label{eq:optimal}
	c_{\mathrm{opt}}\norm{u}{\A_s}
	\le \sup_{\ell\in\N_0}(\#\TT_\ell-\#\TT_0+1)^s\eta_\ell
	\le \const{opt}\norm{u}{\A_s}.
\end{equation}
The constant $\theta_\star$ depends only on $p$, $d$, $\const{shape}$, $\max_{T'\in\TT_0} h_{T'}$, $\norm{f}{L^d(\Omega)}$, the bounds in~\eqref{n:ell}--\eqref{n:decay}, and $\norm{(\div_x A)(\cdot,0)}{L^d(\Omega)}$.
The constants $\const{lin}$ and $q_{\rm lin}$ depend additionally on $\theta$, and $\const{opt}$ depends additionally on $\const{cls}$,  $\const{mark}$, and $s$, while $c_{\rm opt}$ depends only on $ \#\TT_0, \const{child}$, $s$, and if there exists $\ell_0$ with $\eta_{\ell_0}=0$ also on $\ell_0$.
\end{theorem}

\begin{remark}[Convergence of total error]
Standard arguments yield reliability and efficiency (up to oscillations) of the weighted-residual estimator $\eta_H$ for arbitrary polynomial degrees $p\ge1$;
see, e.g.,~\cite[Theorems~3.1 and 3.2]{gmz12} for the case $p=1$ and \cite[proof of Proposition~4.12]{bcnv24} for the linear case and $p\ge1$.
In particular, the estimator is equivalent to the discretization error plus oscillations, and Theorem~\ref{thm:main} also applies to this \emph{total error}. 
\end{remark}

\begin{remark}[Inexact solve]
For the clarity of presentation and to focus on the genuinely novel arguments, we assume that the nonlinear discrete systems~\eqref{eq:galerkin} arising in Algorithm~\ref{alg:afem} are solved exactly. 
We refer to \cite{ghps18,hw20b,ghps21,hpw21,hpsv21,mps27,bglp27} for adaptivity that takes iterative linear and even iterative algebraic solvers into account, yielding optimal rates with respect to the overall computational cost instead of merely the number of mesh elements.
\end{remark}

%% file: residual.tex

In this section, we derive \emph{the} crucial novel auxiliary result to prove the axioms of adaptivity~\cite{cfpp14} of the weighted-residual estimator~\eqref{eq:estimator} for the modified distance~\eqref{eq:dist}. 
Let $T\subset\Omega$ be a compact simplex contained in an element of $\TT_0$. 
Given two polynomials $v,w\in\PP^p(T)$, the difference of the corresponding local residuals is given as
\[
	[f + \div( A(\cdot,\nabla v)] - [f + \div( A(\cdot,\nabla w)]
	= \div[ A(\cdot,\nabla v)- A(\cdot,\nabla w)].
\]
As discussed in Section~\ref{sec:gmz}, if $p=1$ or $A$ is linear in the sense that $A(x,\xi)=A(x)$, we have the usual stability estimate
\[
	h_T\norm{\div[ A(\cdot,\nabla v)- A(\cdot,\nabla w)]}{T}
	\lesssim \norm{\nabla v - \nabla w}{T}. 
\]
The following theorem provides a generalization to the setting of Section~\ref{sec:model}. 

\begin{theorem}[Modified stability of volume residual]\label{thm:comparison}
Suppose that $A$ satisfies \eqref{n:ell}--\eqref{n:decay} and $f\in L^d(\Omega)$. 
Let $p\in\N$ be arbitrary, where for $p=1$, the decay assumption~\eqref{n:decay} and $f\in L^d(\Omega)$ can be omitted. 
Then, there exists $\const{res}>0$ such that for all compact simplices $T\subset\Omega$ contained in an element of $\TT_0$ and polynomials $v,w\in\PP^p(T)$,
\begin{equation}\label{eq:quant}
	\begin{aligned}
		&h_T\norm{\div( A(\cdot,\nabla v)- A(\cdot,\nabla w))}{T}
		\\
		&\quad\le \const{res} \big( \norm{\nabla(v-w)}{T} +\norm{\nabla(v-w)}{T}^{1/2}
			\big(h_T\norm{f+\div A(\cdot,\nabla v)}{T}\big)^{1/2}\big).
	\end{aligned}
\end{equation}
The constant $\const{res}$ depends only on $p$, $d$, shape regularity of $T$, $\max_{T'\in\TT_0} h_{T'}$, $\norm{f}{L^d(\Omega)}$, the bounds in~\eqref{n:ell}--\eqref{n:decay}, and $\norm{(\div_x A)(\cdot,0)}{L^d(\Omega)}$.
\end{theorem}

Theorem~\ref{thm:comparison} relies on the following lemma whose technical proof we defer to Appendix~\ref{sec:hessian}.

\begin{lemma}[Hessian estimate on gradient sublevel sets]\label{lem:sublevel}
Suppose that $A$ satisfies \eqref{n:ell}--\eqref{n:space} and $f\in L^d(\Omega)$.
Let $p\in\N$ and $s\ge1$. 
Then, there exists $\const{hess}>0$ such that for all compact simplices $T\subset\Omega$ contained in an element of $\TT_0$ and polynomials $v\in\PP^p(T)$,
\begin{equation}\label{eq:level}
	h_T^2\int_{T\cap\{|\nabla v|\le s\}}|D^2v|^2\d x
	\le \const{hess} \big(s^2|T|+s|T|^{1/2}h_T\norm{f+\div A(\cdot,\nabla v)}{T}\big).
\end{equation}
The constant $\const{hess}$ depends only on on $p$, $d$, shape regularity of $T$, $\max_{T'\in\TT_0} h_{T'}$, $\norm{f}{L^d(\Omega)}$, the bounds in~\eqref{n:ell}--\eqref{n:space},
and $\norm{(\div_x A)(\cdot,0)}{L^d(\Omega)}$.
\end{lemma}

\begin{proof}[Proof of Theorem~\ref{thm:comparison}]
We split the proof into four steps.

\textbf{Step~1:}
The chain rule~\eqref{eq:chain}, the bounds \eqref{n:ell} and \eqref{n:space}, and an inverse estimate show 
\begin{equation}\label{eq:split}
	\begin{aligned}
		&h_T\norm{\div[ A(\cdot,\nabla v)- A(\cdot,\nabla w)]}{T}
		\\
		&\quad\lesssim \norm{\nabla(v-w)}{T} +h_T\norm{[D_\xi A(\cdot,\nabla v)-D_\xi A(\cdot,\nabla w)]:D^2v}{T}.
	\end{aligned}
\end{equation}
Note that for $p=1$, the last term simply vanishes, which concludes the proof in this case. 

\textbf{Step~2:}
For $p\ge2$, set
\[
	s_0
	\coloneqq \max\{1,2\norm{\nabla(v-w)}{L^\infty(T)}\},
	\qquad s_j
	\coloneqq 2^js_0\quad(j\in\N).
\]
Decompose $T$ into the disjoint sets
\begin{equation}\label{eq:Tj}
	T_0
	\coloneqq T\cap\{|\nabla v|\le s_0\},
	\qquad T_j
	\coloneqq T\cap\{s_{j-1}<|\nabla v|\le s_j\}\quad(j\in\N).
\end{equation}
In this step, we show 
\begin{equation}\label{eq:jac}
	\norm{D_\xi A(\cdot,\nabla v)-D_\xi A(\cdot,\nabla w)}{L^\infty(T_j)}
	\lesssim 2^{-j\sigma}\frac{\norm{\nabla(v-w)}{L^\infty(T)}}{s_j}
	\quad\text{for all }j\in\N_0.
\end{equation}
Taking norms in the fundamental theorem of~\eqref{eq:segment} and using~\eqref{n:decay}, we obtain
\begin{equation}\label{eq:fund2}
	|D_\xi A(\cdot,\nabla v)-D_\xi A(\cdot,\nabla w)|
	\le \const{dec}|\nabla(v-w)|\int_0^1 (1+|\nabla v+t\nabla(w-v)|)^{-1-\sigma} \d t.
\end{equation}
For $j=0$, we simply bound the integral by one.
Since~\eqref{n:ell} alternatively bounds both Jacobians $D_\xi A(\cdot,\nabla v)$ and $D_\xi A(\cdot,\nabla w)$ uniformly, we obtain
\begin{align*}
	\norm{D_\xi A(\cdot,\nabla v)-D_\xi A(\cdot,\nabla w)}{L^\infty(T_0)}
	\lesssim \min\{\norm{\nabla(v-w)}{L^\infty(T)},1\}
	\le 2\,\frac{\norm{\nabla(v-w)}{L^\infty(T)}}{s_0}.
\end{align*}
For $x\in T_j$ with $j\ge1$, its definition~\eqref{eq:Tj} gives for all $t\in[0,1]$,
\[
	|\nabla v(x)+t\nabla(w-v)(x)|
	\ge |\nabla v(x)|-\norm{\nabla(v-w)}{L^\infty(T)}
	\ge s_j/2-s_0/2
	\ge s_j/4 .
\]
Hence, the integral in~\eqref{eq:fund2} is bounded by
\[
	\int_0^1 (1+|\nabla v(x)+t\nabla(w-v)(x)|)^{-1-\sigma} \d t
	\le (1+s_j/4)^{-1-\sigma}
	\lesssim s_j^{-1-\sigma}
	\le \frac{2^{-j\sigma}}{s_j},
\]
where $s_j=2^js_0\ge2^j$.
This proves~\eqref{eq:jac}.

\textbf{Step~3:}
Since $T_j\subseteq\{|\nabla v|\le s_j\}$, \eqref{eq:jac} and Lemma~\ref{lem:sublevel} give
\begin{align*}
	&h_T^2\norm{[D_\xi A(\cdot,\nabla v)-D_\xi A(\cdot,\nabla w)]:D^2v}{T_j}^2
	\\
	&\quad\lesssim 2^{-2j\sigma} \frac{\norm{\nabla(v-w)}{L^\infty(T)}^2}{s_j^2}\,
		h_T^2\int_{T\cap\{|\nabla v|\le s_j\}}|D^2v|^2\d x
	\\
	&\quad\lesssim 2^{-2j\sigma}\norm{\nabla(v-w)}{L^\infty(T)}^2
		\bigg(|T|+\frac{|T|^{1/2}}{s_j}h_T\norm{f+\div A(\cdot,\nabla v)}{T}\bigg).
\end{align*}
The inverse estimate $|T|^{1/2}\norm{\nabla(v-w)}{L^\infty(T)}\lesssim \norm{\nabla(v-w)}{T}$ and $\norm{\nabla(v-w)}{L^\infty(T)}/s_j\le1/2$ further show
\[
	h_T^2\norm{[D_\xi A(\cdot,\nabla v)-D_\xi A(\cdot,\nabla w)]:D^2v}{T_j}^2
	\lesssim 2^{-2j\sigma} \Big(\norm{\nabla(v-w)}{T}^2
		+\norm{\nabla(v-w)}{T}\,h_T\norm{f+\div A(\cdot,\nabla v)}{T}\Big).
\]

\textbf{Step~4:}
Using~\eqref{eq:split} and summing over $j$ prove
\begin{align*}
	&h_T^2\norm{\div[ A(\cdot,\nabla v)- A(\cdot,\nabla w)]}{T}^2
	\\
	&\quad\lesssim \norm{\nabla(v-w)}{T}^2 + \sum_{j=0}^\infty h_T^2\norm{[D_\xi A(\cdot,\nabla v)-D_\xi A(\cdot,\nabla w)]:D^2v}{T_j}^2.
	\\
	&\quad\lesssim \norm{\nabla(v-w)}{T}^2 + \sum_{j=0}^\infty 2^{-2j\sigma} \Big(\norm{\nabla(v-w)}{T}^2 + \norm{\nabla(v-w)}{T}\,h_T\norm{f+\div A(\cdot,\nabla v)}{T}\Big)
\end{align*}
Since $\sigma>0$ implies $\sum_{j=0}^\infty 2^{-2j\sigma}<\infty$, taking the square root and using $(a^2+b^2)^{1/2} \le a + b$ for $a,b\ge0$ conclude the proof of Theorem~\ref{thm:comparison}.
\end{proof}

%% file: proofs.tex

To prove Theorem~\ref{thm:main}, it suffices to verify the axioms of adaptivity \cite{cfpp14} for the estimator and a suitable ``distance'' on the ansatz space instead of the canonical $\norm{\nabla(v-w)}{\Omega}$. 
While \cite{cfpp14} assumes this that this distance is a quasi-metric, the proofs reveal that this function only needs to be nonnegative; see \cite[Section~2.3.1]{feischl15}. 
Instead of the general quasi-orthogonality of \cite{cfpp14}, we verify its relaxed version from~\cite{feischl22}. 
We also mention that the required mesh properties of \cite{cfpp14} are already stated in Section~\ref{sec:meshes}.

\subsection{Modified distance}
Given $\TT_H\in\T$ and $\TT_h\in\T(\TT_H)$, we define for all
$v_H\in\XX_H$ and $v_h\in\XX_h$
\begin{equation}\label{eq:dist}
	\mathbbm{d}_h(v_h,v_H)^2
	:= \norm{\nabla(v_h-v_H)}{L^2(\Omega)}^2
		+\sum_{T\in\TT_h}h_T^2\norm{\div[A(\cdot,\nabla v_h)-A(\cdot,\nabla v_H])}{T}^2.
\end{equation}
In view of~\eqref{eq:pde}, we consistently extend this definition to the exact solution $u$ by
\begin{equation}\label{eq:exactdist}
	\mathbbm{d}_H(u,v_H)^2
	:= \norm{\nabla(u-v_H)}{L^2(\Omega)}^2
		+\sum_{T\in\TT_H}h_T^2\norm{f+\div A(\cdot,\nabla v_H)}{T}^2.
\end{equation}

The nonstandard distance instead of the usual $\norm{\nabla(w - v)}{\Omega}$ will allow us to derive the axioms stability~\eqref{ax:stab} and reduction~\eqref{ax:red} below. 
On the other hand, this requires additional work for \eqref{ax:qo} and \eqref{ax:weak}, which also hold true for the usual distance; see~\cite{gmz12,fn26}. 
We will crucially use the following lemma, which is a consequence of Theorem~\ref{thm:comparison}. 

\begin{lemma}[Distance estimate]\label{lem:distquant}
Suppose that $A$ satisfies \eqref{n:ell}--\eqref{n:decay} and $f\in L^d(\Omega)$.
Let $p\in\N$ be arbitrary, where for $p=1$, the decay assumption~\eqref{n:decay} and $f\in L^d(\Omega)$ can be omitted. 
Then, for all $\TT_H\in\T$, $\TT_h\in\T(\TT_H)$ and all $v_H\in\XX_H$, $v_h\in\XX_h$, we have 
\begin{equation}\label{eq:distquant}
	\mathbbm{d}_h(v_h,v_H)^2
	\le (1+2\const{res}^2) \big(\norm{\nabla(v_h-v_H)}{L^2(\Omega)}^2 + \norm{\nabla(v_h-v_H)}{L^2(\Omega)}\,\eta_H(v_H)\big).
\end{equation}
with the constant $\const{res}$ from Theorem~\ref{thm:comparison} (for elements with maximal shape regularity constant $\const{shape}$).
\end{lemma}

\begin{proof}
Since the mesh weights decrease under refinement, we have
\begin{equation}\label{eq:coarsevol}
	\sum_{T\in\TT_h}h_T^2\norm{f+\div A(\cdot,\nabla v_H)}{T}^2
	\le \sum_{T\in\TT_H}h_T^2\norm{f+\div A(\cdot,\nabla v_H)}{T}^2
	\le \eta_H(v_H)^2 .
\end{equation}
Applying Theorem~\ref{thm:comparison} with $v:=v_H|_T$ and $w:=v_h|_T$ on each $T\in\TT_h$ and summing over all $T\in\TT_h$, we obtain
\begin{align*}
	&\mathbbm{d}_h(v_h,v_H)^2
	= \norm{\nabla(v_h-v_H)}{L^2(\Omega)}^2
		+\sum_{T\in\TT_h}h_T^2
		\norm{\div(A(\cdot,\nabla v_h)-A(\cdot,\nabla v_H))}{T}^2
	\\
	&\quad\le (1+2\const{res}^2) \norm{\nabla(v_h-v_H)}{L^2(\Omega)}^2
		+2\const{res}^2 \sum_{T\in\TT_h}\norm{\nabla(v_h-v_H)}{T}\,
		h_T\norm{f+\div A(\cdot,\nabla v_H)}{T}.
\end{align*}
The Cauchy--Schwarz inequality and~\eqref{eq:coarsevol} yield
\[
	\sum_{T\in\TT_h}\norm{\nabla(v_h-v_H)}{T}\,
		h_T\norm{f+\div A(\cdot,\nabla v_H)}{T}
	\le \norm{\nabla(v_h-v_H)}{L^2(\Omega)}\,\eta_H.
\]
Altogether, we conclude~\eqref{eq:distquant}. 
\end{proof}

\subsection{Axioms of adaptivity}
We formulate the axioms of adaptivity with respect to the nonstandard distance~\eqref{eq:dist}.
Stability~\eqref{ax:stab} and reduction~\eqref{ax:red} follow the formulation of~\cite[Section~3.1]{cfpp14}.
For generalized quasi-orthogonality~\eqref{ax:qo}, we follow~\cite[Section~3.1]{feischl22} and allow for sublinear growth in the number of successive refinements.
Finally, we consider (weak) discrete reliability \eqref{ax:weak} in the sense of~\cite[Section~8.4]{cfpp14}; see also~\cite[Section~2.3.1]{feischl15}. 

\begin{enumerate}[label=\textup{(E\arabic*)},ref=E\arabic*,leftmargin=3.6em]
\item\label{ax:stab} \emph{Stability on nonrefined elements.}
For some $\const{stab}>0$, all $\TT_H\in\T$, $\TT_h\in\T(\TT_H)$, $\UU_H \subseteq \TT_H\cap\TT_h$, and all $v_H \in \XX_H$,  $v_h \in \XX_h$, we have
\[
	|\eta_h(\UU_H;v_h)-\eta_H(\UU_H;v_H)|
	\le \const{stab}\mathbbm{d}_h(v_h,v_H) ,
\]
\item\label{ax:red} \emph{Reduction on refined elements.}
For some $\const{red}>0$ and some $0<\contr{red}<1$, all $\TT_H\in\T$, $\TT_h \in \T(\TT_H)$, and all $v_H \in \XX_H$, $v_h \in \XX_h$, we have
\[
	\eta_h(\TT_h\setminus\TT_H;v_h)^2
	\le \contr{red}\eta_H(\TT_H\setminus\TT_h;v_H)^2+\const{red}\mathbbm{d}_h(v_h,v_H)^2
\]
\item\label{ax:weak} \emph{Discrete reliability.}
For all $\varepsilon>0$, there exists $\const{drel}(\varepsilon)>0$ such that for all $\TT_H\in\T$, $\TT_h\in\T(\TT_H)$, we have
\[
	\mathbbm{d}_h(u_h,u_H)^2
	\le \varepsilon\eta_H^2+\const{drel}(\varepsilon)^2\eta_H(\TT_H\setminus\TT_h)^2.
\]
\item\label{ax:qo} \emph{General quasi-orthogonality.}
For some $\const{orth}>0$ and some $0<\delta\le1$, all $\ell\in\N_0$, and all $N\in\N$, we have
\[
	\sum_{j=\ell}^{\ell+N-1}\mathbbm{d}_{j+1}(u_{j+1},u_j)^2
	\le \const{orth} \, N^{1-\delta} \, \eta_\ell^2 .
\]
\end{enumerate}

\subsection{Stability on nonrefined elements~\eqref{ax:stab}}
For any $\UU_H\subseteq\TT_H\cap \TT_h$, the reverse triangle inequality gives
\begin{align*}
	&|\eta_h(\UU_H;v_h)-\eta_H(\UU_H;v_H)|^2
	\\
	&\quad\le\sum_{T\in\UU_H} h_T^2\norm{\div( A(\cdot,\nabla v_h)- A(\cdot,\nabla v_H))}{T}^2 +\sum_{T\in\UU_H}
		h_T\norm{\lbrack \! \lbrack (A(\cdot,\nabla v_h)-A(\cdot,\nabla v_H))\cdot n \rbrack \! \rbrack}{\partial T\cap\Omega}^2 .
\end{align*}
Note that the first sum is already part of $\mathbbm{d}_h(v_h,v_H)^2$. 
For the second sum, we can use standard arguments:
The Lipschitz continuity of $A$ from~\eqref{n:ell},
a scaled trace inequality, and an inverse estimate yield on each element
$T\in\TT_h$ with outward unit normal $n$,
\begin{align*}
	h_T^{1/2}\norm{(A(\cdot,\nabla v_h)-A(\cdot,\nabla v_H))\cdot n}{\partial T\cap\Omega}
	&\le Lh_T^{1/2}\norm{\nabla(v_h-v_H)}{\partial T}
	\\
	&\lesssim \norm{\nabla(v_h-v_H)}{T}
		+h_T\norm{D^2(v_h-v_H)}{T}
	\\
	&\lesssim \norm{\nabla(v_h-v_H)}{T}.
\end{align*}
Applying this estimate on both sides of each interior face and using uniform shape regularity yields
\[
	|\eta_h(\UU_H;v_h)-\eta_H(\UU_H;v_H)|
	\le \const{stab}\mathbbm{d}_h(v_h,v_H)
\]
with $\const{stab}$ depending only on $L$, $d$, $p$, and $\const{shape}$.

\subsection{Reduction on refined elements~\eqref{ax:red}}
With~\eqref{ax:stab}, the proof is standard:
For any $v_H\in\XX_H$, the jump of the normal flux
$\lbrack \! \lbrack A(\cdot,\nabla v_H)\cdot n \rbrack \! \rbrack$
vanishes on all fine faces in the interior of a coarse element $T\in\TT_H$.
Comparing the weights for each parent and its descendants therefore yields
\[
	\eta_h(\TT_h\setminus\TT_H;v_H)^2
	\le 2^{-1/d}\eta_H(\TT_H\setminus\TT_h;v_H)^2.
\]
Combining this estimate with~\eqref{ax:stab} applied on the same mesh $\TT_h$ to both $v_H\in\XX_H\subseteq\XX_h$ and $v_h\in\XX_h$ with $\UU_h:=\TT_h\setminus\TT_H$ and applying  Young's inequality $(a+b)^2\le(1+\delta)a^2+(1+\delta^{-1})b^2$ with $0<\delta<2^{1/d}-1$, 
we obtain~\eqref{ax:red} with $\contr{red}:=(1+\delta)2^{-1/d}<1$ and $\const{red}:=(1+\delta^{-1})\const{stab}^2$.

\subsection{Discrete reliability~\eqref{ax:weak}}
First, we recall discrete reliability estimates for the usual distance, i.e.,  
\begin{equation}\label{eq:energyrel}
	\norm{\nabla(u_h-u_H)}{L^2(\Omega)}
	\leq \const{drel}' \, \eta_H(\TT_H\setminus\TT_h),
\end{equation}
where the constant $\const{drel}'>0$ depends on $\alpha$, $d$, $\const{shape}$, and $p$; see, e.g., \cite[Theorem~3.3]{gmz12} and \cite[Section 2.6(e)]{mps27}. 
The standard proof carries over verbatim to the setting of Section~\ref{sec:flux}.

Young's inequality applied to the second term of the right-hand side in~\eqref{eq:distquant} shows
\begin{equation}\label{eq:distqual}
	\mathbbm{d}_h(u_h,u_H)^2
	\le C(\varepsilon)\norm{\nabla(u_h-u_H)}{L^2(\Omega)}^2 + \varepsilon\eta_H^2
	\quad\text{for all }\varepsilon>0 .
\end{equation}
With~\eqref{eq:energyrel}, this yields discrete reliability~\eqref{ax:weak},
with $\const{drel}(\varepsilon)>0$ depending only on~$\varepsilon$, $d$, $\alpha$, $p$, $\const{shape}$, and $\const{res}$ from Theorem~\ref{thm:comparison}.

\subsection{General quasi-orthogonality~\eqref{ax:qo}}
Let $\ell\in\N_0$ and $N\in\N$ be arbitrary.
The recent general quasi-orthogonality~\cite[Theorem~1 and Section~2]{fn26} for strongly monotone Lipschitz continuous nonlinear problems with nested ansatz spaces yields some $0<\delta_0\le1$ such that
\begin{equation}\label{eq:energyqo}
	\sum_{j=\ell}^{\ell+N-1} \norm{\nabla(u_{j+1}-u_j)}{L^2(\Omega)}^2
	\lesssim N^{1-\delta_0}\norm{\nabla(u_{\ell+N}-u_\ell)}{L^2(\Omega)}^2
	\lesssim N^{1-\delta_0}\eta_\ell^2 ,
\end{equation}
where the last inequality follows from discrete reliability~\eqref{eq:energyrel}.
We further recall that \eqref{ax:stab}--\eqref{ax:weak} imply quasi-monotonicity of the estimator in the sense that there exists $\const{mon}>0$ such that
\begin{equation}\label{eq:quasimon}
	\eta_h \le \const{mon} \eta_H \quad \text{for all } \TT_H\in\T, \TT_h\in\T(\TT_H);
\end{equation}
see, e.g., \cite[Lemma~3.5]{cfpp14} for the simple argument.

Lemma~\ref{lem:distquant}, quasi-monotonicity \eqref{eq:quasimon}, the standard general quasi-orthogonality~\eqref{eq:energyqo}, and the Cauchy--Schwarz inequality gives
\begin{align*}
	& \sum_{j=\ell}^{\ell+N-1}\mathbbm{d}_{j+1}(u_{j+1},u_j)^2
	\lesssim \sum_{j=\ell}^{\ell+N-1}\norm{\nabla(u_{j+1}-u_j)}{L^2(\Omega)}^2+
		\sum_{j=\ell}^{\ell+N-1}\norm{\nabla(u_{j+1}-u_j)}{L^2(\Omega)} \, \eta_j 
	\\
	& \qquad \leq \sum_{j=\ell}^{\ell+N-1}\norm{\nabla(u_{j+1}-u_j)}{L^2(\Omega)}^2+ \const{mon} \, \eta_\ell \, N^{1/2}
		\bigg(\sum_{j=\ell}^{\ell+N-1}\norm{\nabla(u_{j+1}-u_j)}{L^2(\Omega)}^2\bigg)^{1/2}
		\\
	& \qquad \lesssim \big(N^{1-\delta_0}+N^{1-\delta_0/2}\big) \, \eta_\ell^2 .
\end{align*}
Hence, the generalized quasi-orthogonality~\eqref{ax:qo} holds with $\delta \coloneqq \delta_0/2$.
The exponent $0<\delta\leq1$ depends only on~$\alpha$ and $L$, 
while $\const{orth}$ depends additionally on $d$, $p$, $\const{shape}$, $\const{mon}$, and $\const{res}$ from Theorem~\ref{thm:comparison}

%% file: lemma.tex

In this section, we provide the detailed proof of Lemma~\ref{lem:sublevel}. 

\subsection{Auxiliary results}
We start with the following elementary auxiliary results for polynomials and matrices.   

\begin{lemma}[Polynomial sublevel estimate]\label{lem:polynomial}
Let $n,p\in\N$ and $Q\in\PP^{p-1}(\R^n)^n$.
Then, there exists a constant $C(n,p)>0$ such that for all $s>0$,
\begin{equation}
	\int_{\{|Q|\le s\}}|\det DQ|\d x 
	\le C(n,p) s^n.
\end{equation}
\end{lemma}

\begin{proof}
For $p=1$, $Q$ is constant and the assertion is trivially satisfied. 
We split the proof for $p\ge2$ into two steps. 

\textbf{Step~1:} The set $\{\det DQ=0\}$ contributes nothing to the integral.
For any bounded measurable set $E\subset \R^n$, the area formula~\cite[Section~3.3.2, Theorem~3.8]{eg15} gives 
\begin{align*}
	\int_{E\cap \{|Q|\le s\}}|\det DQ|\d x
	&= \int_{E\cap \{|Q|\le s\}\cap\{\det DQ\ne0\}}|\det DQ|\d x
	\\
	&= \int_{\{|y|\le s\}} \#\{x\in E:Q(x)=y,\ \det DQ(x)\ne0\}\d y. 
\end{align*}

\textbf{Step~2:}
We uniformly bound the cardinality in the last term. 
Fix $y\in\R^n$.
Choose any finite collection of distinct points $x_1,\dots,x_N$ with
\[
	Q(x_j)
	= y,
	\qquad \det DQ(x_j)\ne0
	\qquad (j
	= 1,\dots,N).
\]
For each $j$, the fundamental theorem of calculus gives
\[
	Q(x)-Q(x_j)
	= B_j(x)(x-x_j),
	\qquad B_j(x)
	\coloneqq \int_0^1 DQ\big(x_j+t(x-x_j)\big)\d t.
\]
Each entry of $B_j$ is a polynomial in $x$ of degree at most $p-2$.
Hence, $q_j\coloneqq \det B_j\in\PP^{n(p-2)}(\R^n)$.
At $x_j$ we have $B_j(x_j)=DQ(x_j)$ and thus $q_j(x_j)\ne0$.
For $i\ne j$,
\[
	B_j(x_i)(x_i-x_j)
	= Q(x_i)-Q(x_j)
	= 0.
\]
Since $x_i-x_j\ne0$, the matrix $B_j(x_i)$ is singular, so $q_j(x_i)=0$.
Evaluating a linear relation $\sum_{j=1}^N c_jq_j=0$ at $x_i$ gives $c_iq_i(x_i)=0$ and hence $c_i=0$ for every $i$.
Thus the $q_j$ are linearly independent and $N\le \dim\PP^{n(p-2)}(\R^n)$.
As the finite collection was arbitrary, this bounds the total number of preimages in Step~1 for every $y$.
From Step~1, we thus derive
\begin{align*}
	\int_{E\cap \{|Q|\le s\}}|\det DQ|\d x
	\le s^n |\{|y|\le1\}| \dim\PP^{n(p-2)}(\R^n).
\end{align*}
Since $E$ was arbitrary, the monotone convergence theorem concludes the proof. 
\end{proof}

\begin{lemma}[Matrix estimate]\label{lem:minors}
Let $d\in\{2,3\}$.
Then, there exists a constant $C(d)>0$ depending only on $d$
such that, for all $X\in\R^{d\times d}$,
\[
	|X^2-(\operatorname{tr}X)X|
	\le C(d)
	\begin{cases}
		|\det X| &\text{if }d=2,\\
		|\operatorname{cof}X| &\text{if }d=3.
	\end{cases}
\]
Here, the cofactor matrix $\operatorname{cof}X$ is defined by
\[
	(\operatorname{cof}X)_{ij}
	\coloneqq (-1)^{i+j}\det X_{\widehat i,\widehat j},
\]
where $X_{\widehat i,\widehat j}$ is obtained by deleting row $i$ and column $j$ of $X$.
\end{lemma}

\begin{proof}
For all $i,j\in\{1,\ldots,d\}$, we have
\begin{align*}
	\big(X^2-(\operatorname{tr}X)X\big)_{ij}
	= \sum_{k=1}^d\big(X_{ik}X_{kj}-X_{ij}X_{kk}\big)
	= -\sum_{k\notin\{i,j\}}\det
	\begin{pmatrix}
		X_{ij}&X_{ik}\\
		X_{kj}&X_{kk}
	\end{pmatrix},
\end{align*}
since the terms with $k=i$ or $k=j$ in the last sum vanish.

For $d=2$, the last sum is empty if $i\ne j$ and consists of a single determinant equal to $\det X$ if $i=j$.
Hence, $X^2-(\operatorname{tr}X)X=-(\det X)I$.

For $d=3$, each determinant is, up to sign, an entry of $\operatorname{cof}X$,
since it is obtained by deleting one row and one column of $X$
and possibly permuting the remaining rows and columns.
Consequently,
\[
	\big|\big(X^2-(\operatorname{tr}X)X\big)_{ij}\big|
	\le 2|\operatorname{cof}X|.
\]
Summing the squares over $i,j$ concludes the proof.
\end{proof}

\subsection{Proof of Lemma~\ref{lem:sublevel}}

We are now in the position to prove Lemma~\ref{lem:sublevel}, i.e., 
\begin{equation}\label{eq:level2}
	h_T^2\int_{T\cap\{|\nabla v|\le s\}}|D^2v|^2\d x
	\lesssim \big(s^2|T|+s|T|^{1/2}h_T\norm{f+\div A(\cdot,\nabla v)}{T}\big).
\end{equation}
for all $s\ge1$, simplices $T\subset\Omega$, and $v\in\PP^p(T)$. 

\begin{proof}[Proof of Lemma~\ref{lem:sublevel}]
For $p=1$, the assertion is trivial since $D^2v=0$.
Let $p\ge2$ and $s\ge1$.
Abbreviate $T_t \coloneqq T\cap\{|\nabla v|\le t\}$ for $t>0$ and choose
\begin{equation}\label{eq:S}
	S
	\coloneqq 2s+h_T^{1-d/2}\norm{f+\div A(\cdot,\nabla v)}{T}.
\end{equation}
Since $h_T^d sS=2s^2|T|+s|T|^{1/2}h_T\norm{f+\div A(\cdot,\nabla v)}{T}$,
it suffices to prove
\begin{equation}\label{eq:level3}
	\int_{T_s}|D^2v|^2\d x
	\lesssim h_T^{d-2}sS.
\end{equation}
We split the proof into two major steps with several substeps.

\textbf{Step 1:} 
We show
\begin{equation}\label{eq:localize}
	\int_{T_s}|D^2v|^2\d x
	\lesssim h_T^{d-2}sS+\frac{s}{S}\int_{T_S}|D^2v|^2\d x.
\end{equation}
Then, it remains to control the integral on the larger sublevel set $T_S$.

\textbf{Step 1a:} We first estimate the Hessian on $T'\cap T_s$ for any subsimplex $T'\subseteq T$.
Fix $i,j\in\{1,\ldots,d\}$. 
Let $\pi_j$ denote the orthogonal projection onto the orthogonal complement $e_j^\perp$ of the span of the $j$-th coordinate vector, which we canonically identify with $\R^{d-1}$.
For each $y\in\pi_j(T')$, consider the polynomial $q_y(t) \coloneqq \partial_i v(y+te_j)$.
Since $q_y'(t)=\partial_{ij}v(y+te_j)$ and $|\partial_i v|\le|\nabla v|$,
Fubini's theorem and Lemma~\ref{lem:polynomial} with $n=1$ give
\begin{align*}
	\int_{T'\cap T_s}|\partial_{ij}v|\d x
	\le \int_{\pi_j(T')}\int_{\{|q_y|\le s\}}|q_y'(t)|\d t\d y
	\lesssim s\,|\pi_j(T')|
	\lesssim s\,\diam(T')^{d-1}.
\end{align*}
Summing over $i,j$ yields
\[
	\int_{T'\cap T_s}|D^2v|\d x
	\lesssim s\,\diam(T')^{d-1}.
\]
For shape-regular $T'$, an inverse estimate then gives
\begin{equation}\label{eq:variation}
	\int_{T'\cap T_s}|D^2v|^2\d x
	\le \norm{D^2v}{L^\infty(T')}\int_{T'\cap T_s}|D^2v|\d x
	\lesssim s h_{T'}^{d-1}\norm{D^2v}{L^\infty(T')}
	\lesssim s h_{T'}^{d/2-1}\norm{D^2v}{T'}.
\end{equation}

\textbf{Step 1b:} If $\norm{\nabla v}{L^\infty(T)}\le S$, we apply~\eqref{eq:variation} with $T'=T$ and another inverse estimate to obtain
\[
	\int_{T_s}|D^2v|^2\d x
	\lesssim s h_T^{d/2-1}\norm{D^2v}{T}
	\lesssim s h_T^{d/2-2}\norm{\nabla v}{T}
	\le h_T^{d-2}sS,
\]
which concludes~\eqref{eq:localize} in this case.

\textbf{Step 1c:}
Since~\eqref{eq:localize} is trivial for $T_s=\emptyset$, it remains to consider the case
\[
	\min_{x\in T}|\nabla v(x)|
	\le s < S
	< \max_{x\in T}|\nabla v(x)|.
\]
We construct a finite collection $\TT'$ of simplices with pairwise disjoint interiors such that
\begin{equation}\label{eq:boxing}
	T_s
	\subseteq \bigcup_{T'\in\TT'}T'
	\subseteq T_S.
\end{equation}
To this end, initialize $\TT' \coloneqq \{T\}$.
As long as there exists $T'\in\TT'$ with $T'\not\subseteq T_S$,
replace $T'$ by those of its two children obtained by newest-vertex bisection
that intersect $T_s$.
This preserves the first inclusion, while termination implies the second.

To see termination, suppose that the procedure selects a simplex $\widehat{T}'$ of generation $m$ relative to $T$, i.e., $|\widehat{T}'|=2^{-m}|T|$, for bisection.
By construction, $\widehat{T}'\cap T_s\ne\emptyset$ and $\widehat{T}'\not\subseteq T_S$.
Hence, there exist $x,y\in \widehat{T}'$ with $|\nabla v(x)|\le s$ and $|\nabla v(y)|>S$.
Since $S\ge2s$, the reverse triangle inequality and the fundamental theorem of calculus yield
\begin{align}\label{eq:parent}
\begin{split}
	S/2
	\le S-s
	< |\nabla v(y)-\nabla v(x)|
	&= \left|\int_0^1 D^2v(x+t(y-x))(y-x)\d t\right|
	\\
	&\le \diam(\widehat{T}')\norm{D^2v}{L^\infty(\widehat{T}')}
	\lesssim 2^{-m/d}h_T\norm{D^2v}{L^\infty(T)}.
\end{split}
\end{align}
Here, we used volume halving and uniform shape regularity of newest-vertex bisection.
Since the right-hand side tends to zero as $m\to\infty$, only finitely many generations can be bisected. 
Hence, the recursion terminates.

Upon termination, each $T'\in\TT'$ has a parent $\widehat{T}'$ that was selected for bisection. 
Hence,~\eqref{eq:parent} yields
\begin{equation}\label{eq:osc}
	S/2
	\le \diam(\widehat{T}')\norm{D^2v}{L^\infty(\widehat{T}')}
	\lesssim h_{T'}^{1-d/2}\norm{D^2v}{T'}.
\end{equation}
The last estimate follows from scaling and norm equivalence,
since the $L^2$ norm on either reference child defines a norm
on the space of polynomials of degree at most $p-2$ on the reference parent.

\textbf{Step 1d:}
Combining~\eqref{eq:boxing} and~\eqref{eq:variation} with $h_{T'}^{d/2-1}\lesssim S^{-1}\norm{D^2v}{T'}$ from~\eqref{eq:osc}, we obtain
\begin{align*}
	\int_{T_s}|D^2v|^2\d x
	= \sum_{T'\in\TT'}\int_{T'\cap T_s}|D^2v|^2\d x
	&\lesssim s\sum_{T'\in\TT'}h_{T'}^{d/2-1}\norm{D^2v}{T'}
	\\
	&\lesssim \frac{s}{S}\sum_{T'\in\TT'}\norm{D^2v}{T'}^2
	\le \frac{s}{S}\int_{T_S}|D^2v|^2\d x.
\end{align*}
Together with Step~1b, this proves~\eqref{eq:localize}.

\textbf{Step 2:}
By~\eqref{eq:localize}, it remains to prove
\begin{equation}\label{eq:rough}
	\int_{T_S}|D^2v|^2\d x
	\lesssim h_T^{d-2}S^2.
\end{equation}

\textbf{Step 2a:}
We first derive a pointwise estimate for the integrand in~\eqref{eq:rough}.
Ellipticity~\eqref{n:ell} applied to the columns of the symmetric Hessian $D^2v$ and elementary linear algebra give
\begin{equation}\label{eq:ellipticity_proof}
	\alpha|D^2v|^2
	\le \sum_{j=1}^d \big(D_\xi A(\cdot,\nabla v)D^2v\,e_j\big)\cdot D^2v\,e_j
	= D_\xi A(\cdot,\nabla v):(D^2v)^2.
\end{equation}
Next, we split
\[
	D_\xi A(\cdot,\nabla v):(D^2v)^2
	= \big(D_\xi A(\cdot,\nabla v):D^2v\big)\Delta v+D_\xi A(\cdot,\nabla v):\big((D^2v)^2-(\Delta v)D^2v\big).
\]
For the first term, $|\Delta v|\le\sqrt d\,|D^2v|$ and Young's inequality yield
\[
	\big|\big(D_\xi A(\cdot,\nabla v):D^2v\big)\Delta v\big|
	\le \frac{d}{2\alpha}|D_\xi A(\cdot,\nabla v):D^2v|^2 + \frac{\alpha}{2}|D^2v|^2.
\]
Absorbing $\alpha|D^2v|^2/2$ on the left-hand side of~\eqref{eq:ellipticity_proof} and using the uniform bound
on $D_\xi A$ from~\eqref{n:ell}, we conclude
\begin{equation}\label{eq:pointwise}
	|D^2v|^2
	\lesssim |D_\xi A(\cdot,\nabla v):D^2v|^2
		+|(D^2v)^2-(\Delta v)D^2v|.
\end{equation}

\textbf{Step 2b:}
For the first term on the right-hand side of~\eqref{eq:pointwise}, we show that
\begin{equation}\label{eq:contraction}
	\norm{D_\xi A(\cdot,\nabla v):D^2v}{T_S}
	\lesssim h_T^{d/2-1}S.
\end{equation}
By the chain rule (see \eqref{eq:chain} with $w=0$), we have
\[
	D_\xi A(\cdot,\nabla v):D^2v
	= \div A(\cdot,\nabla v)- (\div_x A)(\cdot,\nabla v)
	= [f+\div A(\cdot,\nabla v)]-[f+(\div_x A)(\cdot,\nabla v)].
\]
By definition~\eqref{eq:S} of $S$, we have for the first term,
\[
	\norm{f+\div A(\cdot,\nabla v)}{T}
	\le h_T^{d/2-1}S.
\]
Since $A$ is piecewise $C^1$ with respect to the finite mesh $\TT_0$,
we have $(\div_x A)(\cdot,0)\in L^\infty(\Omega)$.
Together with $f\in L^d(\Omega)$, H\"older's inequality thus yields
\[
	\norm{f+(\div_x A)(\cdot,0)}{T}
	\le |T|^{1/2-1/d}\norm{f+(\div_x A)(\cdot,0)}{L^d(\Omega)}
	\lesssim h_T^{d/2-1}.
\]
Since $|\nabla v|\le S$ on $T_S$, $S\ge 2s\ge1$, and $h_T\lesssim1$,
it follows from Lipschitz continuity of the spatial divergence \eqref{n:space} that
\begin{align*}
	\norm{f+(\div_x A)(\cdot,\nabla v)}{T_S}
	&\le \norm{f+(\div_x A)(\cdot,0)}{T_S} +\norm{(\div_x A)(\cdot,\nabla v)-(\div_x A)(\cdot,0)}{T_S}
	\\
	&\le \norm{f+(\div_x A)(\cdot,0)}{T}
		+\const{div}\norm{\nabla v}{T_S}
	\\
	&\le \norm{f+(\div_x A)(\cdot,0)}{T}
		+\const{div}S|T|^{1/2}
	\\
	&\lesssim h_T^{d/2-1}(1+h_TS)
	\lesssim h_T^{d/2-1}S.
\end{align*}
The triangle inequality thus proves~\eqref{eq:contraction}.

\textbf{Step 2c:}
To estimate the second term on the right-hand side of~\eqref{eq:pointwise},
we apply Lemma~\ref{lem:minors} with $X \coloneqq D^2v$.
Integrating~\eqref{eq:pointwise} over $T_S$ and using~\eqref{eq:contraction}, we thus obtain
\begin{equation}\label{eq:reduction}
	\int_{T_S}|D^2v|^2\d x
	\lesssim h_T^{d-2}S^2+
	\begin{cases}
		\displaystyle\int_{T_S}|\det D^2v|\d x &\text{if }d=2,\\
		\displaystyle\int_{T_S}|\operatorname{cof}D^2v|\d x &\text{if }d=3.
	\end{cases}
\end{equation}

\textbf{Step 2d:}
To conclude~\eqref{eq:rough}, it remains to bound the integrals
on the right-hand side of~\eqref{eq:reduction} by $h_T^{d-2}S^2$.

For $d=2$, Lemma~\ref{lem:polynomial} with $Q \coloneqq \nabla v$ directly yields
\[
	\int_{T_S}|\det D^2v|\d x
	\le \int_{\{|Q|\le S\}}|\det DQ|\d x
	\lesssim S^2.
\]

For $d=3$, fix $i,j\in\{1,2,3\}$ and write $x=y+te_j$ as in Step~1a.
Recall that $\pi_i$ denotes the orthogonal projection onto $e_i^\perp$,
which we canonically identify with $\R^2$.
For each $t\in I_j \coloneqq \{x_j:x\in T\}$, consider the polynomial
\[
	Q_t(y)
	\coloneqq \pi_i\nabla v(y+te_j)
	= \big(\partial_k v(y+te_j)\big)_{k\ne i}.
\]
Since $|Q_t(y)|\le|\nabla v(x)|$ and $DQ_t(y)=(D^2v(x))_{\widehat i,\widehat j}$,
Fubini's theorem and Lemma~\ref{lem:polynomial} with $n=2$ yield
\begin{align*}
	\int_{T_S}|(\operatorname{cof}D^2v)_{ij}|\d x
	\le \int_{I_j}\int_{\{|Q_t|\le S\}}|\det DQ_t(y)|\d y\d t
	\lesssim S^2|I_j|
	\lesssim S^2h_T.
\end{align*}
Summing over $i,j$ yields $\int_{T_S}|\operatorname{cof}D^2v|\d x\lesssim h_TS^2$.
Hence,~\eqref{eq:reduction} proves~\eqref{eq:rough} in both cases.

\textbf{Step 2e:}
Combining~\eqref{eq:localize} and~\eqref{eq:rough}, we conclude
\[
	\int_{T_s}|D^2v|^2\d x
	\lesssim h_T^{d-2}sS+\frac{s}{S}h_T^{d-2}S^2
	= 2h_T^{d-2}sS,
\]
which proves~\eqref{eq:level3} and thus \eqref{eq:level2}.
\end{proof}